\documentclass[12pt,reqno]{amsart}
\usepackage[a4paper,margin=1in]{geometry}

\usepackage{microtype}
\usepackage[cal=euler,scr=boondoxo]{mathalfa}
\usepackage{tikz,tikz-cd}
\usetikzlibrary{decorations}
\usepackage{enumitem}

\usepackage[colorlinks,allcolors=blue]{hyperref}

\input{commands.tex}
\defcite\FH{fesler_refined}
\defcite\mac{macdonald_symmetric}
\defcite\MO{maulik_quantum}
\defcite\lehn{lehn_chern}
\defcite\moz{mozgovoy_integrals}
\defcite\chap{chaput_equivariant}

\crefname{conjecture}{Conjecture}{Conjectures}

\def\h{\hbar}
\def\prt{\vdash}

\def\hb#1#2{#1^{[#2]}}

\opr\PM{\mathcal{PM}}

\oper{type}
\def\sums{\sum\nolimits}
\def\prods{\prod\nolimits}

\opr\fch{\mathfrak{ch}}

\oper{Par}

\oper{ct} %coset type
\oper{rt} %rooted type

\def\Ns{\bN_*}
\def\odd{\mathrm{odd}}

\def\K{\mathbbm K} %field
\def\bk{\mathbf k}
\def\hh{\what H}
\def\F{\sF} %Fock space
\def\loc{\mathrm{loc}}

\def\Ja{J^{(\al)}} %Jack symm function
\def\ja{j^{(\al)}} %Jack norm square

\def\D{\mathsf d} %sum over ct^{-1}(\la)

\def\fa{\mathfrak a}

\def\Zs{\bZ_*}

\def\wts{\what\ts}

\oper{es} %Ellingsrud--Strømme classes

\def\angb#1{\big<{#1}\big>}

\def\ze#1{z_{#1}e^{\ell(#1)}}
\def\za#1{z_{#1}\al^{\ell(#1)}}
\def\DD{\sD} %gen fun of d_\la p_\la
\oper{pr}
\oper{Stab}
\def\Da{\sD} %class of C_\la

\begin{document}
\title{Refined $b$-conjecture, Hurwitz theory and Hilbert schemes}
\author{Sergey Mozgovoy}

\address{School of Mathematics, Trinity College Dublin, Dublin 2, Ireland
\newline\indent
Hamilton Mathematics Institute, Dublin 2, Ireland}

\email{mozgovoy@maths.tcd.ie}

\begin{abstract}
We study the equivariant intersection theory of Hilbert schemes of points on the affine plane and its connections with Jack symmetric functions and Hurwitz theory.
We formulate two-parameter positivity conjectures for cup-product coefficients and connected correlators, and prove their integrality. We show that our conjectures are refinements of the matching--Jack and $b$-conjectures.
We also realize weighted $b$-Hurwitz numbers as matrix coefficients of tautological cup-product operators.
\end{abstract}

\maketitle

\section*{Introduction}
The cohomology of Hilbert schemes of points on surfaces is closely related to the representation theory of symmetric groups and the theory of symmetric functions. For the affine plane, the Nakajima--Grojnowski construction identifies the equivariant cohomology of its Hilbert schemes with a bosonic Fock space, while the classes of torus-fixed points correspond to Jack symmetric functions. Under this identification, cup products by characteristic classes of tautological bundles give rise to operators on symmetric functions, closely related to the Jucys--Murphy elements of symmetric groups and to Hurwitz theory.

We begin by recalling the equivariant cohomology of Hilbert schemes of points on the affine plane and introducing the normalized Heisenberg monomials. Their cup products and intersection pairings provide the geometric framework for the positivity conjectures formulated below.

\subsection{Hilbert schemes of \tpdf{$\bA^2$}{A2}}
\label{hilb:intro}
Let $T=\Gm^2$ act on $X=\bA^2$ by
$s\cdot(x,y)=(s_1x,s_2y)$.
Let $\hb Xn$ denote the $n$-th Hilbert scheme of $X$ and let
\[\bH=\bop_{n\ge0}\bH_n,\qquad \bH_n=H^*_T(\hb Xn,\bQ)_\loc,\]
where
$H^*_T(\hb Xn,\bQ)_\loc=H^*_T(\hb Xn,\bQ)\ts_A\K$
and $\K$ is the field of fractions of the ring
$A=H^*_T(\pt,\bQ)
%\iso S(X^*(T)\ts\bQ)
\iso\bQ[t_1,t_2]$.
We denote the cup product on $\bH_n$ by $uv$ or $u\cup v$
and define the $k$-point correlator by
%of the Frobenius algebra $\bH_n$ by
\eq{\label{correl1}
\ang{u_1,\dots,u_k}
=(-1)^n \int_{\hb Xn}u_1\cup\dots\cup u_k\in\K,\qquad
u_1,\dots,u_k\in\bH_n.
}

By the results of Nakajima and Grojnowski
\cite{nakajima_heisenberg,grojnowski_instantons},
the space $\bH$ is canonically isomorphic to the Fock space
associated with the Frobenius algebra
$H=H^*_T(X,\bQ)_\loc\iso\K$.
Thus $\bH$ is also canonically isomorphic to the algebra of symmetric functions
$\La_\K=\K[p_1,p_2,\dots]$,
where $p_k=p_k[\bx]=\sum_{i\ge1}x_i^k$ are power sums.
For $a\in H$ and $n\in\bZ$, let $\fa_n(a)\in\End(\bH)$
denote the Nakajima operator.
For a partition $\la\prt n$, let
\[\D_\la=\frac1{z_\la}p_\la
=\frac1{z_\la}\fa_{-\la_1}(1)\dots \fa_{-\la_{\ell(\la)}}(1)\one\in\bH_n,
\]
where $p_\la=\prod_{i=1}^{\ell(\la)}p_{\la_i}$
and $z_\la=n!/\n{C_\la}=\prod_{i\ge1} i^{m_i(\la)}m_i(\la)!$
for the conjugacy class $C_\la\sbs S_n$ of cycle type $\la$.
For example, $\D_{(1^n)}=1_n$ is the identity of $\bH_n$.

\subsection{Positivity conjectures}
We use notation
\[b=-K_X=t_1+t_2,\qquad e=-e_X=-t_1t_2,\qquad \al=-t_1/t_2.\]
In particular, for $t_2=-1$, we have $\al=e=t_1=b+1$.

For partitions
$\nu,\la^{(1)},\dots,\la^{(k)}\prt n$,
consider the cup-product coefficients (see \cref{cup prod:lm})
\[
c_{\la^{(1)},\dots,\la^{(k)}}^{\nu}
:=[\D_\nu]\rbig{\D_{\la^{(1)}}\cup\dots\cup\D_{\la^{(k)}}}
=\ze\nu\cdot
\ang{\D_\nu,\D_{\la^{(1)}},\dots,\D_{\la^{(k)}}}.
\]

\begin{conjecture}[Cup product positivity]
\label{pos-conj2}
Given partitions
$\nu,\la^{(1)},\dots,\la^{(k)}\prt n$, we have
\[c_{\la^{(1)},\dots,\la^{(k)}}^{\nu}\in\bN[b,e].\]
\end{conjecture}

For example, for $\la,\mu\prt n$ we have
$\D_\la\cup \D_\mu=\sum_{\nu\prt n}c_{\la\mu}^\nu\D_\nu$
for some $c_{\la\mu}^\nu\in \K$.
To prove the above conjecture, it suffices to show that
$c_{\la\mu}^\nu\in \bN[b,e]$ for all $\la,\mu,\nu\prt n$.

For $\la^{(1)},\dots,\la^{(k)}\prt n$,
define the \idef{connected correlators}
$h_{\la^{(1)},\dots,\la^{(k)}}\in\K$ by
\eq{
\label{h:eq}
\begin{gathered}
Z_k=
\sum_{n\ge0}
\sum_{\la^{(1)},\dots,\la^{(k)}\prt n}
\ang{\D_{\la^{(1)}},\dots,\D_{\la^{(k)}}}
\prod_{a=1}^k p_{\la^{(a)}}^{(a)},
\\
e\cdot \log Z_k
=\sum_{n\ge1}\frac1{n}
\sum_{\la^{(1)},\dots,\la^{(k)}\prt n}h_{\la^{(1)},\dots,\la^{(k)}}
\prod_{a=1}^k p_{\la^{(a)}}^{(a)},
\end{gathered}
}
where $p_j^{(a)}=p_j[\bx^{(a)}]$
are independent power-sum variables
for $a\in[k]$ and $j\ge1$.

\begin{conjecture}[Refined $b$-conjecture]
\label{pos-conj3}
Given partitions
$\la^{(1)},\dots,\la^{(k)}\prt n$, $k\ge1$, we have
\[h_{\la^{(1)},\dots,\la^{(k)}}\in\bN[b,e].\]
\end{conjecture}

We will use geometric arguments to prove that
\[c_{\la^{(1)},\dots,\la^{(k)}}^{\nu} \in \bZ[b,e],\qquad
h_{\la^{(1)},\dots,\la^{(k)}}\in\bZ[b,e]
\]
in \cref{c:Z} and \cref{h:Z}, respectively.
We will show in \cref{3-corr pos} that, to prove \cref{pos-conj3},
it suffices to prove that $h_{\la\mu\nu}\in\bQ_{\ge0}[b,e]$.
Moreover, \cref{pos-conj3} implies that
$c_{\la\mu}^\nu\in\bQ_{\ge0}[b,e]$ and hence,
by integrality, implies \cref{pos-conj2} (see \cref{h-c}).

\subsection{Relation to matching--Jack and \tpdf{$b$}{b}-conjectures}
\label{rel to MJ:intro}
Let $\al=b+1$.
The Jack connection coefficients $C_{\la\mu}^\nu(b)$
and the hypermap coefficients $H_{\la\mu}^\nu(b)$
are defined by the generating series
\begin{gather}
\tau_b(p,q,r)
=\sum_{\la}\frac{\Ja_\la(p)\Ja_\la(q)\Ja_\la(r)}{\ja_\la}
=\sum_{n\ge0}\sum_{\la,\mu,\nu\prt n}
\frac{C_{\la\mu}^\nu(b)}{\za\nu}p_\la q_\mu r_\nu,
\label{C inv}
\\
(b+1)\log\tau_b(p,q,r)
=\sum_{n\ge1}\frac1n\sum_{\la,\mu,\nu\prt n}
H_{\la\mu}^\nu(b)p_\la q_\mu r_\nu,
\label{H}
\end{gather}
where $p_j,q_j,r_j$ are independent power-sum variables,
$\Ja_\la$ are Jack symmetric functions \mac
%[VI.10.22],
and $\ja_\la=\angb{\Ja_\la,\Ja_\la}_\al$
for the pairing on~$\La\ts\bQ(\al)$ given by
$\ang{p_\la,p_\mu}_\al=\de_{\la\mu}\za\la$
\mac.
%[VI.1.4].
The matching--Jack conjecture and the $b$-conjecture
by Goulden and Jackson \cite{goulden_connection} assert,
respectively, that
\[C_{\la\mu}^\nu(b)\in\bN[b],\qquad H_{\la\mu}^\nu(b)\in\bN[b].
\]

The polynomiality assertions
$C_{\la\mu}^\nu\in\bQ[b]$ and $H_{\la\mu}^\nu\in\bQ[b]$
were established in \cite{dolpolhkega_gaussian,dolpolhkega_cumulants},
while the integrality assertion $C_{\la\mu}^\nu\in\bZ[b]$
was established in \cite{bendali_integrality}.
We will show in \cref{ref vs unref} that
\[C_{\la\mu}^{\nu}(b)=c_{\la\mu}^\nu(b,b+1),\qquad
H_{\la\mu}^{\nu}(b)=h_{\la\mu\nu}(b,b+1),
\]
which, together with our integrality results, implies that both families lie in $\bZ[b]$.
Therefore our conjectures may be viewed as refinements of the
matching--Jack and $b$-conjectures.
One can show that the $b$-conjecture also implies the operator positivity conjecture of \cite{thibon_operator}, which in turn implies the matching--Jack conjecture.
For other closely related conjectures formulated in terms of Jack symmetric functions,
see \cite{lacroix_combinatorics,bendali_generating,bendali_b}.

\subsection{Hurwitz theory and tautological operators}

Hurwitz numbers \cite{hurwitz_uber} enumerate branched coverings
of complex curves with prescribed ramification data.
Through monodromy, their enumeration can be translated
into the enumeration of factorizations in symmetric groups,
leading to character formulas for Hurwitz numbers.
Various generalizations have been studied, including
double Hurwitz numbers \cite{goulden_jackson_vakil},
monotone Hurwitz numbers \cite{goulden_guay_paquet_novak},
and Hurwitz numbers with completed cycles
\cite{okounkov_gromov,shadrin_spitz_zvonkine}.
Many of these constructions fit into the formalism of
\idef{weighted Hurwitz numbers} \cite{guaypaquet_generating},
where a weight generating function
$G(z)\in1+z\bC\pser z$ controls additional ramification.

An important algebraic tool in Hurwitz theory is the
Jucys--Murphy (JM) action of the algebra of symmetric functions $\La$
on the centers of symmetric-group algebras \cite{jucys_symmetric}.
Under the Frobenius characteristic map, it becomes
an action of $\La$ on the bosonic Fock space, diagonalized by Schur functions,
with eigenvalues determined by the contents of Young diagrams.
This action admits a description in terms of vertex operators
\cite{lascoux_vertex} and provides matrix-coefficient formulas
for weighted Hurwitz numbers \cite{guaypaquet_generating}.

The geometric counterpart of this construction is the
tautological action on the equivariant cohomology of Hilbert schemes,
for a torus $T=\Gm$ acting on $X=\bA^2$ by
$s\cdot(x,y)=(sx,s\i y)$.
The connection between the cohomology algebras of Hilbert schemes
and the centers of symmetric-group algebras was studied
in \cite{lehn_symmetric,qin_hilberta}.
In particular, the classical JM action corresponds,
up to normalization, to cup product by characteristic
classes of tautological bundles \cite{li_hilberta}.

For the action of the two-dimensional torus $T=\Gm^2$ on $\bA^2$,
the fixed-point classes correspond to Jack symmetric functions
\cite{nakajima_jack,vasserot_sur,li_cohomology},
and the eigenvalues of tautological cup-product operators
are determined by the refined contents of Young diagrams.
Thus the tautological action provides a geometric deformation
of the classical JM action.

The \idef{weighted $b$-Hurwitz numbers} $H_k^{G,b}(\mu,\nu)$
were introduced in \cite{chapuy_non} by replacing Schur functions and ordinary contents by Jack symmetric functions and refined contents,
with Jack parameter $\al=b+1$.
For $b=0$, these specialize to the usual weighted
Hurwitz numbers.

In \cref{thm:b-hurwitz-cup} we will give a geometric realization
of weighted $b$-Hurwitz numbers.
For a function $G(z)\in 1+z\bC\pser z$,
define symmetric functions $\cG_k\in\La_\bC$ by
\eq{\label{cG}
\cG(\h)=\sum_{k\ge0}\cG_k\h^k
=\prod_{i\ge1}G(\h x_i).
}
These symmetric functions define cup-product operators $\cG_k^\bul\in\End(\bH)$ on the cohomology of Hilbert schemes.
We will prove that the weighted $b$-Hurwitz coefficients
are given by the matrix coefficients
\[
H_k^{G,b}(\mu,\nu)
=(-1)^k\ang{\D_\mu,\cG_k^\bul\D_\nu}
=(-1)^{k+n}\int_{\hb Xn}
\cG_k(\cO_X^{[n]})\cup\D_\mu\cup\D_\nu
\]
for the specialization $t_2=-1$,
so that $\al=e=b+1$.
This extends the classical Jucys--Murphy description of weighted
Hurwitz numbers to weighted $b$-Hurwitz numbers.
See \cite{fesler_refined,coulter_weingarten} for a different approach.

The paper is organized as follows.
In \cref{hilb}, we recall the Fock-space description of the cohomology of Hilbert schemes, introduce tautological cup-product operators, and establish integrality and factorization results.
In \cref{hilb:A2}, we specialize to the affine plane and describe cup products and correlators using Jack symmetric functions.
In \cref{posit:sec}, we formulate our positivity conjectures, prove the integrality of cup-product coefficients and connected correlators, and relate them to the matching--Jack and $b$-conjectures.
Finally, in \cref{hurw:sec}, we realize weighted $b$-Hurwitz numbers as matrix coefficients of tautological cup-product operators.

\subsection*{AI Declaration}
An LLM was used for exploratory discussions and editorial assistance
during the preparation of this paper.

\subsection*{Acknowledgments}
The author would like to thank
Marvin Anas Hahn for useful discussions.

\subsection*{Conventions}
We write $\bN=\set{0,1,2,\dots}$,
$\Ns=\bN\ms\set0$, $\Zs=\bZ\ms\set{0}$,
and $[n]=\set{1,\dots,n}$ for $n\ge0$.
Given a vector space $V$ with a basis $(v_i)_{i\in I}$ and
an element $w=\sum_{i\in I}a_i v_i\in V$,
we write $[v_i]w$ for the coefficient $a_i$.

\section{Cohomology of Hilbert schemes}
\label{hilb}

The cohomology of Hilbert schemes carries two structures
central to our arguments: the Heisenberg action
and cup product by tautological characteristic classes.
We recall these constructions, and then establish the integrality
of normalized Heisenberg monomials and the factorization
of equivariant correlators.

\subsection{Fock spaces}
Let $\K$ be a field of characteristic zero.
A quadratic space over $\K$ is a \fdd vector space $H$ equipped with a non-degenerate
symmetric bilinear form $(-,-)$.
The \idef{Heisenberg algebra} of $H$ is the graded Lie algebra
\[
\hh=H[t^{\pm1}]\oplus\K\bc
\]
with the central element $\bc$ and the Lie bracket
\[
[a_m,b_n]=m\de_{m,-n}(a,b)\bc,
\qquad a_m=at^m,\ b_n=bt^n,
\]
for $a,b\in H$ and $m,n\in\bZ$.
The grading on $\hh$ is defined by
$\deg a_n=-n$ and $\deg\bc=0$.
Let $\hh_+=H[t]$ and $\hh_-=t\i H[t\i]$.
The \idef{Fock space} of $H$ is the $\hh$-module
\[
\F=\F(H)=\Ind^{\hh}_{\hh_+\oplus\K\bc}\K
\iso S(\hh_-),
\]
where $\hh_+$ acts as zero and $\bc$ acts as the identity
on $\K$.
It inherits the grading $\F=\bop_{n\ge0}\F_n$, with
$\dim \F_0=1$ and $\dim \F_n<\infty$ for all $n$.
The element $\one\in \F_0$ corresponding to $1\in\K$
is called the \idef{vacuum}.
By abuse of notation, we denote by $a_n=at^n$
both the element of $\hh$ and the corresponding operator
on $\F$, also denoted by $\fa_n(a)$.

There is a unique symmetric bilinear pairing on $\F$
such that $\ang{\one,\one}=1$ and $a_n$
is adjoint to $a_{-n}$ for all $n\in\bZ$ and $a\in H$.
Explicitly, for $m_i,n_j>0$ and $a_i,b_j\in H$, we have
\eq{\label{pairing-fock}
\ang{
\prods_{i=1}^r \fa_{-m_i}(a_i)\one,
\prods_{j=1}^s \fa_{-n_j}(b_j)\one
}
=\de_{r,s}\sum_{\si\in S_r}
\prod_{i=1}^r m_i\de_{m_i,n_{\si(i)}}(a_i,b_{\si(i)}).
}
This pairing is non-degenerate, and the homogeneous
components of $\F$ are mutually orthogonal.

\begin{example}
\label{F=La:ex}
Consider the rank-one quadratic space $H=\K a$ with
$(a,a)=c\in\K^\xx$, and let $\F=\F(H)$.
% be the Fock space.
Let $\La$ be the ring of symmetric functions and
let $\La_\K=\La\ts\K$.
Consider the isomorphism of graded vector spaces
\eq{\label{La-F}
\Phi_{\La\F}:\La_\K\isoto\F,\qquad
p_\la=p_{\la_1}\dots p_{\la_{\ell(\la)}}
\mto a_{-\la}\one=a_{-\la_1}\dots a_{-\la_{\ell(\la)}}\one,
}
where $\la$ is a partition
and $p_n=\sum_{i\ge1}x_i^n\in\La$ for $n\ge1$.
Under this isomorphism, the pairing \cref{pairing-fock}
on $\F$ corresponds to the pairing on $\La_\K$ given by
%(\cf \mac[p.~377])
\eq{\label{pairing-La1}
\ang{p_\la,p_\mu}_c=\de_{\la\mu}z_\la c^{\ell(\la)}.
}
For $n>0$, the operator $a_{-n}$ corresponds to
multiplication by $p_n$ and the operator $a_n$
corresponds to $nc\dd_n=nc\frac{\dd}{\dd p_n}$.
\end{example}

\begin{remark}[Plethystic notation]
\label{plet}
In what follows,
we will sometimes use plethystic notation related to \la-rings
(see \eg \cite{atiyah_group,getzler_mixed}).
For a \la-ring $A$, its \idef{plethysm} is the map
\[\La\xx A\to A,\qquad (f,a)\mto f\circ a=f[a],\]
such that $(-\circ a):\La\to A$ is a ring morphism and $e_n[a]=\la^n(a)$ for all $a\in A$ and $n\ge1$.
The maps $\psi^n=p_n[-]:A\to A$ for $n\ge1$ are ring morphisms, called \idef{Adams operations}.
If $c\in A$ satisfies $\psi^n(c)=c$ for all $n\ge1$,
then $p_\la[ca]=\prod_{i=1}^{\ell(\la)}cp_{\la_i}[a]
=c^{\ell(\la)}p_\la[a]$.

The ring $\La$ is a \la-ring with Adams operations $\psi^n(p_m)=p_{mn}$.
In particular, $p_n[\bx]=p_n$ for $\bx=p_1=\sum_{i\ge1}x_i$.
We use notation $p_n^{(i)}=p_n[\bx^{(i)}]$ for the power sums in the $i$-th factor of $\La^{\ts k}$
and write $p^{(i)}=(p^{(i)}_n)_{n\ge1}$.
Let $\K$ be equipped with the binomial \la-ring structure
with Adams operations $\psi^n=\id$ for all $n\ge1$.
Then $\La_\K=\La\ts\K$ inherits a \la-ring structure
with Adams operations $\psi^n(cp_m)=cp_{mn}$ for $c\in\K$ and $m,n\ge1$.
For the Hall inner product
$\ang{p_\la,p_\mu}=\de_{\la\mu}z_\la$ \mac[I.4.7]
and $c\in\K^\xx$, we have
\[\ang{p_\la[c\bx],p_\mu[\bx]}=c^{\ell(\la)}\ang{p_\la,p_\mu}
=\ang{p_\la,p_\mu}_c.\]
\end{remark}

\subsection{Nakajima operators}
The Heisenberg representation has a geometric realization
on the cohomology of Hilbert schemes, constructed using
correspondences that add or remove punctual subschemes.
We recall this construction and the resulting Fock-space
identification.

Let $X$ be a smooth quasi-projective complex variety
equipped with an action of an algebraic torus $T\iso\Gm^d$.
We have
\[
H_T^*(X^T,\bQ)\iso H^*(X^T,\bQ)\ts A,
\qquad
A=H_T^*(\pt,\bQ)\iso S(X^*(T)\ts\bQ).
\]
Let $\K$ be the field of fractions of $A$.
For an $A$-module $V$, let $V_\loc=V\ts_A \K$.
By the localization theorem,
for the embedding $\io:X^T\emb X$, the maps
\[
\io^*:H_T^*(X,\bQ)\to H_T^*(X^T,\bQ),\qquad
\io_*:H_T^*(X^T,\bQ)\to H_T^*(X,\bQ)
\]
satisfy
\[
\io^*\io_*(a)=\fe_T(N)\cdot a,\qquad
a\in H_T^*(X^T,\bQ),\quad N=N_{X^T/X}.
\]
Moreover, the map
\[
\io^*:H_T^*(X,\bQ)_\loc\to H_T^*(X^T,\bQ)_\loc
\]
is an algebra isomorphism with inverse
$a\mto\io_*(a/\fe_T(N))$.
If $X^T$ is projective, we define
\[
\int_X a
=\int_{X^T}\frac{\io^*a}{\fe_T(N)}\in\K,
\qquad a\in H_T^*(X,\bQ)_\loc.
\]

Assume now that $X$ is a smooth surface and $X^T$
is projective.
For simplicity we assume that $H^\odd(X^T,\bQ)=0$.
The Hilbert scheme $\hb Xn$ carries an induced
$T$-action, and $(\hb Xn)^T$ is projective.
We define $H=H_T^*(X,\bQ)_\loc$ and
\eqs{
\bH=\bop_{n\ge0}\bH_n,\qquad
\bH_n=H_T^*(\hb Xn,\bQ)_\loc.
}
We equip $\bH$ with the pairing such that $\bH_n$ are mutually orthogonal and
\eq{\label{pairing-H}
\ang{u,v}=(-1)^n\int_{\hb Xn}u\cup v,\qquad u,v\in \bH_n.
}

In particular, $H=\bH_1$ is a Frobenius algebra over $\K$
with the product $\mu(u,v)=uv=u\cup v$
and the coproduct and counit
\[
\de=-\De_*:H\to H\ts H,\qquad
\eps=-\int_X:H\to \K,
\]
where $\De:X\to X\xx X$ is the diagonal.
The Euler element is
\[e=\mu\de(1)=-e_X=-\fe_T(T_X).\]

The corresponding Fock space $\F=\F(H)$ is canonically isomorphic to $\bH$ as a module over the Heisenberg algebra $\hh$.
More precisely, let $\one=1\in\bH_0=\K$ be the \idef{vacuum}.
For $n>0$ and $a\in H$, define the operator
$\fa_{-n}(a):\bH\to\bH$ of degree $n$,
called the \idef{Nakajima operator}, as follows.
For $m\ge0$, let
\[\hb Q{m+n,m}
=\sets{(\ksi,x,\eta)\in\hb X{m+n}\xx X\xx \hb Xm}
{\ksi\sps\eta,\,\supp(I_\eta/I_{\ksi})=\set x},\]
and let $p_1,p_2,p_3$ denote the corresponding projections.
Then
\[
\fa_{-n}(a):\bH_m\to\bH_{m+n},\qquad
u\mto p_{1*}\rbr{
[\hb Q{m+n,m}]\cdot p_2^*a\cdot p_3^*u}.
\]
Let $\fa_n(a)=\fa_{-n}(a)^*:\bH_{m+n}\to\bH_m$
be the adjoint with respect to the pairing
\cref{pairing-H}.
Let $\fa_0(a)=0$.
This defines linear maps
\[
\fa_n:H\to\End(\bH),\qquad n\in\bZ.
\]

The following result is due to Nakajima and Grojnowski
\cite{nakajima_heisenberg,grojnowski_instantons}
(see also \cite{ellingsrud_intersection,lehn_chern}
and \cite{nakajima_lectures,lehn_lectures,qin_hilbert}).

\begin{theorem}
The Nakajima operators satisfy the commutation relations
\[
[\fa_m(a),\fa_n(b)]
=m\de_{m,-n}(a,b)\cdot\id_\bH,
\]
hence define an action of the Heisenberg algebra $\hh$
on $\bH$, with $\bc$ acting as the identity.
Moreover, there is a unique $\hh$-module isomorphism
\eq{\label{F-H}
\Phi_{\F\bH}:\F(H)\isoto\bH}
sending the vacuum vector to the vacuum vector.
This isomorphism preserves the pairings.
\end{theorem}

\subsection{Tautological bundles and tautological action}
\label{sec:taut bun}

The Fock-space realization describes the underlying
vector space, but does not directly determine its
cup-product structure.
To study cup products, we consider operators defined
by characteristic classes of tautological bundles.

Let $E$ be a $T$-equivariant vector bundle on $X$.
Its \idef{tautological bundle} on $\hb Xn$ is
\[
\hb En=p_{1*}(\cO_{Z_n}\ts p_2^*E),
\]
where $Z_n\sbs\hb Xn\xx X$ is the universal subscheme
and $p_1,p_2$ are the projections.
It is a vector bundle of rank $n\rk(E)$.

For every symmetric function $f\in\La$,
consider the characteristic class
\[f(\hb En)=f(x_1,x_2,\dots)\in\bH_n,\]
where~$x_i$ are the Chern roots of $\hb En$.
In particular, for $k\ge1$, we have
$\ch_k(\hb En)=\frac1{k!}p_k(\hb En)$.
Cup products with these classes define a linear map
\eq{\label{taut action}
f^\bul(E):\bH\to\bH,\qquad
\bH_n\ni u\mto f(\hb En)\cup u\in\bH_n.
}
This defines an action of the algebra $\La$ on $\bH$,
which we call the \idef{tautological action} associated with $E$.
The operators $f^\bul(E)$ are self-adjoint, since for all $u,v\in\bH_n$ we have
\[\ang{f^\bul(E)u,v}
=(-1)^n\int_{\hb Xn}f(\hb En)uv
=\ang{u,f^\bul(E)v}.
\]
In particular, the \idef{Chern character operators} are defined by
\[
\fch_k(E)=\frac1{k!}p_k^\bul(E):\bH_n\to\bH_n,\qquad
u\mto\ch_k(\hb En)\cup u.
\]
For example, we have $\ch_0(\hb \cO n_X)=n$,
hence $\fch_0(\cO_X)(u)=nu$ for $u\in\bH_n$.
Therefore $\bd=\fch_0(\cO_X)$ is the degree operator on $\bH$.
%Note that $\fch_0(E)\one=0$, since $\one\in\bH_0$ has degree $0$.

\subsection{Normalized monomials and correlators}
\label{cor fact:sec}

We introduce normalized Heisenberg monomials, which
will serve as a distinguished basis for studying cup products.
We also consider generating series of their correlators
and establish a factorization formula that reduces
their computation to the affine plane.

For $a\in H=H^*_T(X,\bQ)_\loc$ and $\la\prt n$, define
the normalized monomial
\eq{\label{d-general}
\D_\la(a)
=\frac1{z_\la}\prod_{i=1}^{\ell(\la)}\fa_{-\la_i}(a)\one
\in\bH_n
}
and define the generating series (\cf \mac[I.4.1])
\eq{\label{d-gen ser}
\DD_a[\bx]
=\sum_\la \D_\la(a)p_\la[\bx]
=\exp\rbr{\sum_{n\ge1}\frac{\fa_{-n}(a) p_n[\bx]}n}\one\in\bH\wts\La_\K.
}

In what follows, we define integrality as belonging to the image of integral cohomology in rational cohomology.

\begin{theorem}\label{d equiv integral}
Let $T$ be an algebraic torus acting on a smooth quasi-projective surface~$X$.
Then for every $\la\prt n$, the class
\[
\D_\la=\frac{1}{z_\la}\prod_{i=1}^{\ell(\la)}\fa_{-\la_i}(1)\one
\in H_T^*(\hb Xn;\bQ)
\]
is integral.
\end{theorem}

\begin{proof}
We follow the argument of Qin--Wang \cite[Lemma~3.6]{qin_integral}.
By the equivariant version of Lehn's formula
\cite[Theorem~4.6]{lehn_chern}
(see also \cite[Remark 5.2]{chaput_equivariant}),
\[
(-1)^i c_i^T(\cO_X^{[n]})
=\sum_{\substack{\la\prt n\\ \ell(\la)=n-i}}\D_\la.
\]
%Lehn's proof extends to equivariant Chow groups, since the
%tautological exact sequence is equivariant and the geometric
%proof of the commutator identity in \cite[Theorem~3.5]{lehn_chern}
%applies equally to equivariant correspondences.

Consider the equivariant version of the Fock space
product \cite{grojnowski_instantons}.
Let $\Ga$ be the closure of the graph of the disjoint-union map
$\hb Xm\times\hb Xn\dashrightarrow X^{[m+n]}$
and let $p_1,p_2,p_3$ be projections.
The projection $p_3$ is proper, since $\Gamma$ is a
closed subvariety of the relative incidence variety
of triples $(\xi,\eta,\zeta)$ with
$\xi,\eta\sbs\zeta$, which is projective over
$X^{[m+n]}$.
We define
\[u\star v=p_{3*}\rbr{[\Ga]\cdot p_1^*u\cdot p_2^*v}.\]
This product preserves integral classes.
By \cite[\S3]{grojnowski_instantons},
the product corresponds to multiplication in the symmetric algebra under the Fock-space identification.
In particular, $p_\la\star p_\mu=p_{\la\cup\mu}$
(for $p_\la=\prod_{i=1}^{\ell(\la)}\fa_{-\la_i}(1)\one$).

We proceed by induction on $n$. If $\la=(1^{m_1}2^{m_2}\dots)$
has at least two distinct parts, then
$\D_\la=\mathop{\star}_{i\ge1}\D_{(i^{m_i})}$
is integral by induction.
If $\la=(i^m)$, then
\[
\D_\la=(-1)^{n-m}c_{n-m}^T(\cO_X^{[n]})
-\sum_{\substack{\nu\prt n,\ \ell(\nu)=m\\\nu\ne\la}}\D_\nu.
\]
Every partition in the sum has at least two distinct parts,
so the corresponding classes are integral by the preceding argument.
\end{proof}

For $a=(a_1,\dots,a_k)\in H^k$,
define the generating series of $k$-point correlators
(see \cref{correl1}) by
\eq{\label{Z_Xk}
Z_{X,k}(a;\bp)
=\sum_{n\ge0}
\sum_{\la^{(1)},\dots,\la^{(k)}\prt n}
\ang{\D_{\la^{(1)}}(a_1),\dots,\D_{\la^{(k)}}(a_k)}
\prod_{i=1}^k p_{\la^{(i)}}^{(i)}
=\ang{\DD_{a_1}[\bx^{(1)}],\dots,\DD_{a_k}[\bx^{(k)}]},
}
where $\bp=(p^{(1)},\dots,p^{(k)})$ and
$p_n^{(i)}=p_n[\bx^{(i)}]$ for $i\in[k]$ and $n\ge1$
(see \cref{plet}).
If $a_1=\dots=a_k=1$, we simply write $Z_{X,k}(\bp)$.

If $x\in X^T$ is an isolated point, then the torus $T$ acts on $T_x X\iso\bA^2$ with the unique fixed point.
Therefore we may define the corresponding local series
$Z_{x,k}=Z_{T_xX,k}$.

\begin{theorem}[Correlator factorization]
\label{cor fact}
Let $T$ be an algebraic torus acting on a smooth quasi-projective surface~$X$ so that $X^T$ is finite.
Let $a=(a_1,\dots,a_k)\in H^k$.
Then
\[
Z_{X,k}(a;\bp)
=\prod_{x\in X^T}
Z_{x,k}\rbr{a_1|_x\,p^{(1)},\dots,a_k|_x\,p^{(k)}},
\]
where $cp^{(i)}$ means the substitution
$p_n^{(i)}\mapsto cp_n^{(i)}$ for every $n\ge1$.
\end{theorem}

\begin{proof}
Let $X_x=T_xX$ for $x\in F=X^T$.
Choosing $T$-equivariant formal coordinates at $x\in F$ gives $\hat\cO_{X,x}\iso\hat\cO_{X_x,0}$.
Since every $T$-fixed subscheme is supported on $F$,
we obtain an identification
\[
(X^{[n]})^T
\iso\bigsqcup_{\ov{\bn\in\bN^F}{\sum_x n_x=n}}
\prod_{x\in F}(X_x^{[n_x]})^T.
\]
By equivariant localization and the Künneth formula, this induces
an isomorphism
\[
\Phi:\bH_X\isoto\bts*_{x\in F}\bH_{X_x}.
\]
It respects the cup products and correlators, since the normal
bundles of the fixed loci decompose into the corresponding local
normal bundles.

The Nakajima correspondences are compatible with restriction
to open subsets. A correspondence adding a subscheme of length
$m$ at a point in a neighborhood of $x$ acts on the factor
$\bH_{X_x}$ and leaves the other factors unchanged.
Hence, for $b\in H$,
\[
\Phi\fa_{-m}(b)\Phi^{-1}
=\sum_{x\in F}b|_x\,\fa_{-m}^{(x)}(1),
\]
where $\fa_{-m}^{(x)}(1)$ acts on the factor $\bH_{X_x}$.
Using the exponential presentation \eqref{d-gen ser}
and the commutativity of operators acting on different factors,
we obtain
\[
\Phi(\DD_b[\bx])
=\bts*_{x\in F}\DD_{b|_x}^{(x)}[\bx].
\]
Therefore
\[
Z_{X,k}(a;\bp)
=\prod_{x\in F}
\ang{\DD_{a_1|_x}^{(x)}[\bx^{(1)}],\dots,
\DD_{a_k|_x}^{(x)}[\bx^{(k)}]}
=\prod_{x\in F}
Z_{x,k}(a_1|_x\,p^{(1)},\dots,a_k|_x\,p^{(k)}).
\qedhere
\]
\end{proof}

\section{Hilbert schemes of points on \tpdf{$\bA^2$}{A2}}
\label{hilb:A2}

We now specialize to the affine plane with its standard
two-dimensional torus action.
In this setting, the Fock-space description is closely
related to Jack symmetric functions, which allow us
to describe tautological cup-product operators and
their correlators explicitly.

\subsection{Hilbert schemes of \tpdf{$\bA^2$}{A2}}
Let $T=\Gm^2$ act on $X=\bA^2$ by
\[s\cdot(x,y)=(s_1x,s_2y).\]
The fixed-point locus is $X^T=\set{0}$, and
\[
H_T^*(X,\bQ)\iso A=H_T^*(\pt,\bQ)=\bQ[t_1,t_2],
\]
where $t_1,t_2$ are the equivariant Chern roots of $T_X$.
We have $H=H_T^*(X)_\loc=\K=\bQ(t_1,t_2)$.
In what follows, we use notation
\eq{b=-K_X=t_1+t_2,\qquad e=-e_X=-t_1t_2,\qquad \al=-t_1/t_2,}
where $K_X$ is the equivariant canonical class of $X$.
For $1\in H$, we have
\eq{
\de(1)=-\De_*(1)=e(1\ts 1),\qquad
(1,1)=\eps(1)=-\int_X 1=\frac1e.
}
Consider the isomorphism (see \cref{La-F,F-H})
\eq{\label{La-H}
\Phi_{\La\bH}:\La_\K\isotob{\Phi_{\La\F}}\F(H)
\isotob{\Phi_{\F\bH}}\bH.}
It maps $p_\la\in\La_\K$ to
$\fa_{-\la_1}(1)\dots\fa_{-\la_{l}}(1)\one\in\bH$ for $l=\ell(\la)$.
The pairing on $\bH$ corresponds to the pairing on $\La_\K$ given by
\eq{\label{H-pairing on La}
\ang{p_\la,p_\mu}_\bH
=\de_{\la\mu}\frac{z_\la}{e^{\ell(\la)}}.
}

\begin{remark}
Since $e=-t_1t_2$ and $\al=-t_1/t_2=t_1^2/e$, we obtain
(see \cref{plet})
\[\ang{p_\la[t_1\bx],p_\mu[t_1\bx]}_\bH
=t_1^{2\ell(\la)}\ang{p_\la,p_\mu}_\bH
=\de_{\la\mu}\za\la
=\ang{p_\la,p_\mu}_\al,
\]
hence generally
$\ang{f[t_1\bx],g[t_1\bx]}_\bH=\ang{f,g}_\al$ for $f,g\in\La_\K$.
\end{remark}

\begin{remark}
Later we will use specialization $t_2=-1$, in which case
\eq{e=\al=t_1=b+1.}
Another specialization is $t_1=-t_2=t$, in which case
$b=0$, $e=t^2$ and $\al=1$.
It corresponds to the action of $T=\Gm$ on $X=\bA^2$ by
$s\cdot(x,y)=(sx,s\i y)$.
\end{remark}

For $f\in\La$,
we denote the tautological cup-product operator
$f^\bul(\cO_X)\in\End(\bH)\iso\End(\La_\K)$
simply by $f^\bul$ \cref{taut action}.
This defines the \idef{tautological action} of $\La$ on $\bH$,
given by the ring morphism
\eq{\label{taut action2}
\rho_\bH:\La\to\End(\bH),\qquad
f\mto f^\bul,\qquad
f^\bul u=f(\hb \cO n_X)\cup u,\quad u\in\bH_n.
}

\subsection{Spectrum of cup-product operators}
For $f\in\La$, we can determine the spectrum of $f^\bul\in\End(\bH)$
using localization.
The torus-fixed points of~$\hb Xn$ are indexed by
partitions $\la\prt n$ and correspond to the monomial ideals
\eq{
I_\la=\rbr{x^{\la_i}y^{i-1}\col i\ge1}\sbs\bC[x,y].
}
The corresponding fiber of the tautological vector bundle
$\hb\cO n_X$ is
\[
\hb \cO n_{X,I_\la}
=\bC[x,y]/I_\la\iso\bop_{(i,j)\in\la}\bC x^{j-1}y^{i-1}.
\]
%where $[\la]=\sets{(i,j)\in\Ns^2}{j\le\la_i}$ is  the Young diagram of $\la$.
Under the isomorphism $\bH\iso \La_\K$
the equivariant fundamental class $[I_\la]\in\bH_n$
is mapped to
(see \cite{nakajima_jack,vasserot_sur,li_cohomology} and \cite[(10)]{okounkov_quantumb})
\eq{\label{J-hilb}
\sJ_\la=t_2^{\n\la}t_1^{\ell(\cdot)}\Ja_\la
=t_2^{\n\la}\Ja_\la(t_1p_1,t_1p_2,\dots),
}
where $\Ja_\la$ is the integral Jack polynomial with parameter
$\al=-t_1/t_2$ \mac[VI.10.22]
and~$t_1^{\ell(\cdot)}$ acts on $p_\mu$ by multiplication by $t_1^{\ell(\mu)}$.
We have $\sJ_\la(t_1,t_2)=\sJ_{\la'}(t_2,t_1)$.

\begin{remark}
The substitution
$t_1^{\ell(\cdot)}f=f(t_1p)=f(t_1p_1,t_1p_2,\dots)$ for $f\in\La_\K$
is better understood using \la-rings (see \cref{plet}).
Let $\La_\K=\La\ts\K$ have the \la-ring structure
with Adams operations $\psi^n(cp_m)=cp_{mn}$ for $c\in\K$ and $m,n\ge1$.
Then, for $\bx=p_1=\sum_{i\ge1}x_i$,
we have $p_\la[t_1\bx]=t_1^{\ell(\la)}p_\la$,
hence $f[t_1\bx]=t_1^{\ell(\cdot)}f$ for all $f\in\La$.
Therefore $\sJ_\la=t_2^{\n\la}\Ja_\la[t_1\bx]$ and
\eq{\label{JJ}
\ang{\sJ_\la,\sJ_\mu}_\bH
=t_2^{2\n\la}\angb{\Ja_\la[t_1\bx],\Ja_\mu[t_1\bx]}_\bH
=t_2^{2\n\la}\angb{\Ja_\la,\Ja_\mu}_\al.
}
\end{remark}

The weights of $\hb\cO n_{X,I_\la}=\bC[x,y]/I_\la$ are
\[-t_1(j-1)-t_2(i-1)
=t_2 c_\al(s),\qquad s=(i,j)\in\la,\]
where $\al=-t_1/t_2$ and
\eq{\label{al-cont}
c_\al(s)=\al(j-1)-(i-1)}
is the $\al$-content of $s=(i,j)$.
Therefore, for $f\in\La$, we have
\eq{\label{fJ}
f^\bul \sJ_\la
=f\rbr{t_2 c_\al(s)\col s\in\la}\cdot \sJ_\la.
}

\begin{remark}
Consider the action of $\Gm$ on $X=\bA^2$ given by $s(x,y)=(sx,s\i y)$.
It corresponds to the specialization $t_1=-t_2=t$ so that
$\al=1$ and $e=t^2$.
We have
\[J_\la^{(1)}=\frac{n!}{\dim V_\la}s_\la,\qquad \la\prt n,\]
where $V_\la$ is the irreducible $S_n$-representation
corresponding to $\la$.
Using $q_k=tp_k$, we obtain $\ang{q_\la,q_\mu}_\bH
=t^{\ell(\la)+\ell(\mu)}\ang{p_\la,p_\mu}_\bH=\de_{\la\mu}z_\la$
and (\cf \cite{vasserot_sur})
\[\sJ_\la
=(-t)^{\n\la}\frac{n!}{\dim V_\la}s_\la(q_1,q_2,\dots),
\]
where the Schur function is expressed in the power sums $q_k$.
\end{remark}

\subsection{Correlators and Jack symmetric functions}

The fixed-point description also allows us to express
intersection pairings in terms of Jack symmetric functions.
We use this correspondence to obtain explicit generating
series for equivariant correlators.

\begin{lemma}
%For $t_2=-1$, $t_1=\al$ and $\la\prt n$,
For $\al=-t_1/t_2$ and $I_\la=(x^{\la_i}y^{i-1}\col i\ge1)$, we have
\[\ja_\la:=\angb{\Ja_\la,\Ja_\la}_\al
=(-1)^n t_2^{-2n}\fe_T(T_{I_\la}\hb Xn).\]
\end{lemma}

\begin{proof}
It follows from \mac[VI.10.16-21-22] that
$\ja_\la=c_\la(\al)c'_\la(\al)$, where
\begin{gather}
c_\la(\al)=\prod_{s\in\la}(\al a(s)+l(s)+1),\qquad
c'_\la(\al)=\prod_{s\in\la}(\al a(s)+l(s)+\al),
\end{gather}
$a(s)=\la_i-j$ is the arm length
and $l(s)=\la'_j-i$ is the leg length of $s=(i,j)\in\la$.

The tangent weights at $I_\la$ are
\cite[Lemma 3.2]{ellingsrud_homology}
\eq{(a(s)+1)t_1-l(s)t_2,\qquad -a(s)t_1+(l(s)+1)t_2,\qquad s\in\la.}
Therefore
\[(-1)^n\fe_T(T_{I_\la}\hb Xn)
=t_2^{2n}\prod_{s\in\la}\rbig{(a(s)+1)\al+l(s)}
\rbig{a(s)\al+(l(s)+1)}
=t_2^{2n}\ja_\la.
\qedhere
\]
\end{proof}

Recall that the $k$-point correlator on the Frobenius algebra
$\bH_n$ is defined by
\[
\ang{u_1,\dots,u_k}
=(-1)^n \int_{\hb Xn}u_1\cup\dots\cup u_k,\qquad u_i\in\bH_n.
\]
Let $\D_\la\in\bH$ correspond to $\frac1{z_\la}p_\la\in\La_\K$
(\cf \cref{d-general}).

\begin{theorem}\label{corr-Jack}
Let $t_2=-1$, so that $\al=e=t_1$.
For every $k\ge1$, we have
\[
\sum_{\mu^{(1)},\dots,\mu^{(k)}\prt n}
\ang{\D_{\mu^{(1)}},\dots,\D_{\mu^{(k)}}}
\prod_{i=1}^k p_{\mu^{(i)}}^{(i)}
=\sum_{\la\prt n}
\frac{\prod_{i=1}^k J_\la^{(\al)}(p^{(i)})}{j_\la^{(\al)}},
\]
where $p^{(1)},\dots,p^{(k)}$ are independent families
of power sums.
\end{theorem}

\begin{proof}
Let $i_\la:\pt\emb \hb Xn$ be the embedding of the torus fixed point $I_\la$.
By equivariant localization and
$t_2^{2n}j_\la^{(\al)}=(-1)^n \fe_T(T_{I_\la}X^{[n]})$,
we have
\[
\ang{u_1,\dots,u_k}
=\sum_{\la\prt n}
\frac{\prod_{i=1}^k i_\la^*u_i}{t_2^{2n}j_\la^{(\al)}}.
\]

Under the isomorphism $\bH\iso\La_\K$,
our pairing satisfies $\ang{p_\la,p_\mu}_\bH=\de_{\la\mu}z_\la/e^{\ell(\la)}$.
Therefore
\[\te^\la_\mu(\al):=[p_\mu]\Ja_\la=\frac{e^{\ell(\mu)}}{z_\mu}
\angb{\Ja_\la,p_\mu}_\bH.
\]
We have $\sJ_\la=i_{\la*}(1)=t_2^n\Ja_\la(t_1 p)$.
By the projection formula,
\begin{multline*}
i_\la^*\D_\mu=\int_{\hb Xn}i_{\la*}(1)\cup \D_\mu
=(-t_2)^n\angb{\Ja_\la(t_1 p),p_\mu/z_\mu}_\bH
=(-t_2)^n t_1^{\ell(\mu)}\angb{\Ja_\la,p_\mu/z_\mu}_\bH
\\
=(-t_2)^n (t_1/e)^{\ell(\mu)}\te^\la_\mu(\al)
=(-t_2)^{n-\ell(\mu)}\te^\la_\mu(\al).
\end{multline*}
Using $t_2=-1$, we obtain
\[
\ang{\D_{\mu^{(1)}},\dots,\D_{\mu^{(k)}}}
=\sum_{\la\prt n}
\frac{\prod_{i=1}^k\te^\la_{\mu^{(i)}}(\al)}{\ja_\la}
=\sbr{\prods_{i=1}^k p_{\mu^{(i)}}^{(i)}}
\sum_{\la\prt n}
\frac{\prod_{i=1}^k J_\la^{(\al)}(p^{(i)})}{j_\la^{(\al)}}.
\qedhere
\]
\end{proof}

\section{Positivity conjectures}
\label{posit:sec}

We study the coefficients of cup products in the basis
of normalized Heisenberg monomials, as well as the
corresponding connected correlators.
We formulate positivity conjectures for these invariants,
prove their integrality, and relate them to the
matching--Jack and $b$-conjectures.

\subsection{Cup-product positivity}
As in the introduction, we consider the basis
$\D_\la=\frac1{z_\la}p_\la$, $\la\prt n$, of $\bH_n$.
For example,
\eq{\D_{(1^n)}=\frac1{n!}p_1^n
=\frac1{n!}\fa_{-1}(1)^n\one
}
is the identity $1_n$ of the Frobenius algebra $\bH_n$.
The pairing on $\bH_n$ satisfies
\cref{H-pairing on La}
\[\ang{\D_\la,\D_\mu}=\frac{\de_{\la\mu}}{\ze\la}.\]
Therefore
\eq{[\D_\la]u=\ze\la\ang{\D_\la,u},\qquad u\in\bH_n.
}

\begin{lemma}\label{cup prod:lm}
For partitions $\nu,\la^{(1)},\dots,\la^{(k)}\prt n$, we have
\[
c_{\la^{(1)},\dots,\la^{(k)}}^{\nu}
:=[\D_\nu]\rbig{\D_{\la^{(1)}}\cup\dots\cup\D_{\la^{(k)}}}
=\ze\nu\cdot
\ang{\D_\nu,\D_{\la^{(1)}},\dots,\D_{\la^{(k)}}}.
\]
\end{lemma}
\begin{proof}
Let $u={\D_{\la^{(1)}}\cup\dots\cup\D_{\la^{(k)}}}\in\bH_n$.
Then
\[
[\D_\nu]u=\ze\nu\ang{\D_\nu,u}
=\ze\nu \ang{\D_\nu,\D_{\la^{(1)}},\dots,\D_{\la^{(k)}}}.
\qedhere
\]
\end{proof}

The assertion of \cref{pos-conj2} is that
$c_{\la^{(1)},\dots,\la^{(k)}}^{\nu}\in\bN[b,e]$
for partitions $\nu,\la^{(1)},\dots,\la^{(k)}\prt n$.
\begin{example}\label{c:ex}
For $k=0$, we have \[c^\nu_\emptyset=\ze\nu\ang{\D_\nu,1_n}=\de_{\nu,(1^n)}.\]
For $k=1$, we have
\[c^\nu_\la=\ze\nu\ang{\D_\nu,\D_\la}=\de_{\nu,\la}.\]
\end{example}

\begin{example}
For $n=2,3$, we have
\[
\begin{aligned}
\D_{(2)}^2
&=b\,\D_{(2)}+e\,\D_{(1^2)},\\
\D_{(3)}^2
&=(2b^2+e)\D_{(3)}
  +2be\,\D_{(2,1)}+2e^2\D_{(1^3)},\\
\D_{(2,1)}^2
&=3\D_{(3)}+b\,\D_{(2,1)}+3e\,\D_{(1^3)}.
\end{aligned}
\]
For $n=4$, some further structure constants are
\[
c_{(4),(4)}^{(4)}=6b^3+7be,\qquad
c_{(4),(4)}^{(2^2)}=6b^2e+2e^2,\qquad
c_{(2^2),(2^2)}^{(2^2)}=b^2+2e.
\]
\end{example}

\begin{lemma}\label{c3-k}
Assume that $c_{\la\mu}^\nu\in\bN[b,e]$ for all $\la,\mu,\nu\prt n$.
Then \cref{pos-conj2} is true.
\end{lemma}

\begin{proof}
If $c_{\la\mu}^\nu\in\bN[b,e]$ for all $\la,\mu,\nu\prt n$,
then the subset
\[P_n=\sets{\sums_{\la\prt n}c_\la\D_\la}
{c_\la\in\bN[b,e]\ \forall\la}\sbs\bH_n\]
is a semiring.
But this implies that
$\D_{\la^{(1)}}\cup\dots\cup\D_{\la^{(k)}}\in P_n$ for all $k\ge2$.
Therefore $c_{\la^{(1)},\dots,\la^{(k)}}^{\nu}\in\bN[b,e]$.
\end{proof}

\begin{theorem}\label{c:Z}
For $\nu,\la^{(1)},\dots,\la^{(k)}\prt n$, we have
$c_{\la^{(1)},\dots,\la^{(k)}}^{\nu}\in\bZ[b,e]$.
\end{theorem}

\begin{proof}
We have $e=-i_{0*}(1)$ for the inclusion $i_0:\set0\emb X$.
Therefore the class
\[
v_\nu=\prod_{i=1}^{\ell(\nu)}\fa_{-\nu_i}(e)\one=\ze\nu \D_\nu
\]
is integral and supported on the punctual Hilbert scheme,
which is projective.
We have $\ang{\D_\la,v_\nu}=\de_{\la\nu}$, hence
\[
c_{\la^{(1)},\dots,\la^{(k)}}^\nu
=\ang{\D_{\la^{(1)}},\dots,\D_{\la^{(k)}},v_\nu}.
\]
Since the classes $\D_\la$ are integral by \cref{d equiv integral},
equivariant integration with compact support gives
$c_{\la^{(1)},\dots,\la^{(k)}}^\nu\in\bZ[t_1,t_2]$.
Finally, exchanging the two coordinates of $X=\bA^2$
shows that these coefficients are symmetric in $t_1,t_2$.
Hence
$c_{\la^{(1)},\dots,\la^{(k)}}^\nu\in\bZ[b,e]$.
\end{proof}

\begin{corollary}\label{integral basis}
The classes $\D_\la$, $\la\prt n$, form a basis of
$H_T^*(\hb Xn,\bZ)$ over $\bZ[t_1,t_2]$.
\end{corollary}

\begin{proof}
The classes $\D_\la$ are integral by \cref{d equiv integral}.
For $u\in H_T^*(\hb Xn,\bZ)$, write
$u=\sum_{\la\prt n}a_\la\D_\la$ after localization.
By the proof of \cref{c:Z}, the classes $v_\nu$
are integral and compactly supported. Hence
$a_\nu=\ang{u,v_\nu}\in\bZ[t_1,t_2]$.
By the cell decomposition of $\hb Xn$
(see \eg \cite{gottsche_hilberta}),
its equivariant cohomology is free over
$\bZ[t_1,t_2]$.
Hence localization is injective, proving the assertion.
\end{proof}

\subsection{Refined \tpdf{$b$}{b}-conjecture}
Besides cup-product coefficients, we consider connected
correlators obtained by taking the logarithm of the
generating series of intersection pairings.
Their positivity gives a second conjecture, which
refines the classical $b$-conjecture.

For $k\ge1$, define the generating series
(\cf \cref{Z_Xk})
\eq{\label{Zk2}
Z_k(p^{(1)},\dots,p^{(k)})
=\sum_{n\ge0}
\sum_{\la^{(1)},\dots,\la^{(k)}\prt n}
\ang{\D_{\la^{(1)}},\dots,\D_{\la^{(k)}}}
\prod_{i=1}^k p_{\la^{(i)}}^{(i)},
}
where $p^{(1)},\dots,p^{(k)}$ are independent families
of power sums.
Define the connected correlators
$h_{\la^{(1)},\dots,\la^{(k)}}\in\K$ by \cref{h:eq}
\eq{
e\cdot \log Z_k
=\sum_{n\ge1}\frac1{n}
\sum_{\la^{(1)},\dots,\la^{(k)}\prt n}h_{\la^{(1)},\dots,\la^{(k)}}
\prod_{a=1}^k p_{\la^{(a)}}^{(a)}.
}
The assertion of \cref{pos-conj3} is that
$h_{\la^{(1)},\dots,\la^{(k)}}\in\bN[b,e]$ for all
$\la^{(1)},\dots,\la^{(k)}\prt n$.
It follows from \cref{c:Z} that
$h_{\la^{(1)},\dots,\la^{(k)}}\in\bQ[b,e^{\pm1}]$,
but we will prove below that
$h_{\la^{(1)},\dots,\la^{(k)}}\in\bZ[b,e]$.

\begin{example}
We have (\cf \cref{c:ex})
\begin{gather*}
Z_1=\sum_{n\ge0}\sum_{\la\prt n}\ang{\D_\la,1_n}p_\la
=\sum_{n\ge0}\frac1{n!e^n}p_{(1^n)}=\exp(p_1/e),
\\
Z_2
=\sum_{n\ge0}\sum_{\la,\mu\prt n}\ang{\D_\la,\D_\mu}p_\la q_\mu
=\sum_\la \frac1{\ze\la}p_\la q_\la
=\exp\rbr{\frac1e\sum_{n\ge1}\frac{p_n q_n}n}.
\end{gather*}
Therefore $h_\la=\de_{\la,(1)}$
and $h_{\la\mu}=\de_{\la,(n)}\de_{\mu,(n)}$.
\end{example}

\begin{example}
We have
\begin{gather*}
h_{(2),(2),(2)}=b,\qquad
h_{(2),(2),(1^2)}=1,\\
h_{(3),(3),(3)}=2b^2+e,\qquad
h_{(3),(3),(2,1)}=3b,\qquad
h_{(3),(2,1),(2,1)}=3,\\
h_{(4),(4),(4)}=6b^3+7be,\qquad
h_{(4),(4),(2^2)}=3b^2+e,\qquad
h_{(2^2),(2^2),(2^2)}=1.
\end{gather*}
\end{example}

\begin{theorem}\label{h:Z}
For $\la^{(1)},\dots,\la^{(k)}\prt n$, we have
$h_{\la^{(1)},\dots,\la^{(k)}}\in\bZ[b,e]$.
\end{theorem}

\begin{proof}
Let $T=\Gm^2$ act on $Y=\bP^2$ by
$s\cdot[x\col y\col z]=[s_1x\col s_2y\col z]$.
Let $R=H^*_T(\pt,\bZ)=\bZ[t_1,t_2]$.
For the fixed point $x_0=[0\col 0\col 1]$, put
$\ga=-i_{x_0*}(1)\in H_T^*(Y,\bZ)$.
Then $\ga|_{x_0}=e$,
while $\ga$ restricts to zero at the other fixed points.

For a variable $u$ and a partition $\la$, define
\[
d_\la^Y(u)
=\frac{1}{z_\la}\prods_{i=1}^{\ell(\la)}
\fa_{-\la_i}(1+u\la_i\ga)\one.
\]
In particular, $d_\la^Y(0)=d_\la^Y$.
We have $z_\la=im_i(\la)z_{\la\ms\set i}$ if $m_i(\la)>0$, hence
\[
\dd_u d_\la^Y(u)\Big|_{u=0}
=\sum_{i: m_i(\la)>0} \fa_{-i}(\ga)d_{\la\ms\set i}^Y.
\]
By \cref{d equiv integral} and the integrality of
Nakajima operators, both $d_\la^Y(0)$ and
$\partial_ud_\la^Y(0)$ are integral.

Consider the series
\[
Z_Y(u)
=\sum_{n\ge0}\sum_{\la^{(1)},\dots,\la^{(k)}\prt n}
\ang{d_{\la^{(1)}}^Y(u),
d_{\la^{(2)}}^Y,\dots, d_{\la^{(k)}}^Y}
\prod_{j=1}^k p_{\la^{(j)}}^{(j)}
\]
and $Z'_Y=\dd_u Z_Y$.
Since $Y$ is projective, we have
$Z_Y(0),Z'_Y(0)\in R\pser \bp
=R\pser{p^{(j)}_i\col j\in[k],\,i\ge1}$.
As $Z_Y(0)$ has constant term $1$, it follows that
\begin{equation}\label{marked integral}
\dd_u\log Z_Y(u)\Big|_{u=0}
=\frac{Z'_Y(0)}{Z_Y(0)} \in R\pser \bp.
\end{equation}

Using \cref{cor fact}
(the proof applies unchanged when the class in each Nakajima operator
depends on its index) and the fact that $\ga|_{x_0}=e$ and
$\ga|_x=0$ for $x\ne x_0$,
we have
\[
\frac{Z_Y(u)}{Z_Y(0)}
=\frac{Z_k(p^{(1)}(u),p^{(2)},\dots,p^{(k)})}
{Z_k(p^{(1)},p^{(2)},\dots,p^{(k)})},
\]
where $p_i^{(1)}(u)=(1+uie)p_i^{(1)}$.
Taking the logarithmic derivative at $u=0$, we obtain
\[
\dd_u \log Z_Y(u)\Big|_{u=0}
=e\sum_{i\geq1}ip_i^{(1)}
\frac{\partial}{\partial p_i^{(1)}}\log Z_k
=\sum_{n\geq1}\sum_{\la^{(1)},\dots,\la^{(k)}\prt n}
h_{\la^{(1)},\dots,\la^{(k)}}
\prod_{j=1}^k p_{\la^{(j)}}^{(j)}.
\]
Together with \eqref{marked integral}, this implies
$h_{\la^{(1)},\dots,\la^{(k)}}\in\bZ[t_1,t_2]$.
Finally, exchanging the two coordinates of $X=\bA^2$
shows that these coefficients are symmetric in $t_1,t_2$.
Hence
$h_{\la^{(1)},\dots,\la^{(k)}}\in\bZ[b,e]$.
\end{proof}

\subsection{Relation to matching--Jack and \tpdf{$b$}{b}-conjectures}
Recall that the Jack connection coefficients $C_{\la\mu}^\nu(b)$
and the hypermap coefficients $H_{\la\mu}^\nu(b)$ are defined by
\cref{C inv,H}
\begin{gather*}
\tau_b(p,q,r)
=\sum_{\la}\frac{\Ja_\la(p)\Ja_\la(q)\Ja_\la(r)}{\ja_\la}
=\sum_{n\ge0}\sum_{\la,\mu,\nu\prt n}
\frac{C_{\la\mu}^\nu(b)}{\za\nu}p_\la q_\mu r_\nu,
\\
(b+1)\log\tau_b(p,q,r)
=\sum_{n\ge1}\frac1n\sum_{\la,\mu,\nu\prt n}
H_{\la\mu}^\nu(b)p_\la q_\mu r_\nu,
\end{gather*}
where $\al=b+1$ and $p_j,q_j,r_j$ are independent power-sum variables.

\begin{theorem}
\label{ref vs unref}
For $\la,\mu,\nu\prt n$, we have
\[C_{\la\mu}^{\nu}(b)=c_{\la\mu}^\nu(b,b+1),\qquad
H_{\la\mu}^{\nu}(b)=h_{\la\mu\nu}(b,b+1).
\]
In particular, $C_{\la\mu}^{\nu}\in\bZ[b]$ and
$H_{\la\mu}^{\nu}\in\bZ[b]$.
\end{theorem}
\begin{proof}
Set $t_2=-1$, so that $\al=e=t_1=b+1$.
By \cref{corr-Jack}, we have
\[
Z_3=\sum_{n\ge0}\sum_{\la,\mu,\nu\prt n}
\ang{\D_\la,\D_\mu,\D_\nu}p_\la q_\mu r_\nu
=\sum_{n\ge0}\sum_{\rho\prt n}
\frac{\Ja_\rho(p) \Ja_\rho(q) \Ja_\rho(r)}
{\ja_\rho}
=\ta_b(p,q,r).
\]
Therefore
\[
c_{\la\mu}^\nu(b,b+1)
=\ze\nu\ang{\D_\la,\D_\mu,\D_\nu}
=\za\nu[p_\la q_\mu r_\nu]\ta_b(p,q,r)
=C_{\la\mu}^\nu(b).
\]
Similarly,
\[h_{\la\mu\nu}(b,b+1)
=ne\cdot[p_\la q_\mu r_\nu]\log Z_3
=n(b+1)\cdot[p_\la q_\mu r_\nu]\log \ta_b(p,q,r)
=H_{\la\mu}^\nu(b).
\qedhere
\]
\end{proof}

\subsection{Further properties of connected correlators}

We show that the positivity conjecture for connected
correlators reduces to the case of three insertions.
The proof uses a gluing formula for Fock-space correlators
and the combinatorics of connected graphs.

\begin{lemma}
\label{3-corr pos}
Assume that $h_{\la\mu\nu}\in\bQ_{\ge0}[b,e]$
for all $\la,\mu,\nu\prt n$, $n\ge1$.
Then
\[
h_{\la^{(1)},\dots,\la^{(k)}}\in\bQ_{\ge0}[b,e],\qquad
\la^{(1)},\dots,\la^{(k)}\prt n,\quad k\ge1.
\]
\end{lemma}

\begin{proof}
The statement for $k=1,2$ is clear.
We proceed by induction on $k\ge3$.
For $p_\la=p_\la[\bx]$ and $q_\la=p_\la[\by]$,
we have
\[
\exp\rbr{e\sums_{i\ge1}i\dd_{p_i}\dd_{q_i}}p_\la q_\mu
\Big|_{p=q=0}
=\de_{\la\mu}\prod_{i\ge1}(ei)^{m_i(\la)}m_i(\la)!
=\de_{\la\mu}\ze\la.
\]
Consider the series
$\DD[\bx]=\sum_\la \D_\la p_\la[\bx]\in\bH\wts\La_\K$
\cref{d-gen ser}.
Let $A_i=\DD[\bx^{(i)}]$ for $i\in[k]$
and let $B_i=\DD[\by^{(i)}]$ for $i\in[l]$.
Then
\[Z_k=\ang{A_1,\dots,A_k},\qquad
Z_l=\ang{B_1,\dots,B_l}.\]
Since
$\ang{\D_\la,\D_\mu}=\frac{\de_{\la\mu}}{\ze\la}$,
we have
$\ang{u,v}=\sum_\la \ze\la\ang{\D_\la,u}\ang{\D_\la,v}$
for $u,v\in\bH$.
Therefore we obtain the gluing formula
(using $p_i=p_i[\bx^{(1)}]$ and $q_i=p_i[\by^{(1)}]$)
\begin{multline*}
\exp\rbr{e\sums_{i\ge1}i\dd_{p_i}\dd_{q_i}}
Z_k(p,\dots)Z_l(q,\dots)
\Big|_{p=q=0}\\
=\sum_\la \ze\la \ang{\D_\la,A_2\dots A_k}
\ang{\D_\la,B_2\dots B_l}
=\ang{A_2\dots A_k,B_2\dots B_l}=Z_{k+l-2}.
\end{multline*}

Let $F_k=\log Z_k$.
Then \cref{graph exp formula},
applied to $A(p)=F_k(p,\dots)$, $B(q)=F_l(q,\dots)$
and $\De=\sum_{i\ge1}ei\dd_{p_i}\dd_{q_i}$,
expresses $F_{k+l-2}$ as a sum over connected bipartite graphs
whose vertices are weighted by coefficients of
$F_k$ and $F_l$, and whose edges are weighted
by $ei$ for some $i\ge1$.

By induction on $k$ (for $l=3$ and $k+l-2=k+1$), each vertex contributes a factor
$e^{-1}$ times an element of $\mathbb Q_{\ge0}[b,e]$,
while each edge contributes a positive integer times $e$.
After multiplying by the exterior factor $e$ in $e\cdot\log Z_{k+l-2}$,
the contribution of a connected graph $\Gamma$ contains
\[
e^{|E(\Gamma)|-|V(\Gamma)|+1}
=e^{b_1(\Gamma)}.
\]
Since $b_1(\Gamma)\ge0$ and all combinatorial
coefficients are nonnegative rational numbers,
every coefficient of $eF_{k+l-2}$ belongs to
$\mathbb Q_{\ge0}[b,e]$.
\end{proof}

The following result is a bipartite version of the
Feynman graph formula
(see \eg
%\cite[Lemma~3.4.1]{costello_renormalization}
\cite{costello_renormalization,abdesselam_feynman}).
We include a short proof for completeness.

\begin{lemma}\label{graph exp formula}
Let $A(p)$ and $B(q)$ be formal power series in families of
variables $p=(p_i)_{i\in I}$ and $q=(q_j)_{j\in J}$, respectively,
and let
$\De=\sum_{i\in I,j\in J}c_{ij}\dd_{p_i}\dd_{q_j}$.
Then
\eq{
\exp(u\De)\exp(A+B)
=\sum_{[\Ga]}
\frac{u^{|E(\Ga)|}}{|\Aut \Ga|}w(\Ga),
}
where the sum is over isomorphism classes of edge-labeled bipartite (multi)graphs $\Ga=(V^-\sqcup V^+,E,s)$
with the incidence map $s:E\to V^-\xx V^+$ and labeling
$\ell=(i,j):E\to I\xx J$,
and
\[
w(\Ga)=\prod_{v\in V}w(v) \prod_{h\in E}c_{i(h),j(h)},
\qquad
w(v)=
\begin{cases}
\rbr{\prod_{h\ni v}\dd_{p_{i(h)}}} A(p),
& v\in V^-,\\[6pt]
\rbr{\prod_{h\ni v}\dd_{q_{j(h)}}} B(q),
& v\in V^+.
\end{cases}
\]
Moreover,
\eq{
\log\rbig{\exp(u\De)\exp(A+B)}
=\sum_{[\Ga]\textup{ connected}}
\frac{u^{|E(\Ga)|}}{|\Aut \Ga|}w(\Ga).
}
\end{lemma}

\begin{proof}
We expand $\exp(A+B)=\sum_{r,s\ge0}A^rB^s/(r!s!)$
and interpret the factors $A$ and $B$ as vertices in $V^-$ and $V^+$,
respectively.
By the Leibniz rule, each occurrence of
$c_{ij}\dd_{p_i}\dd_{q_j}$ in the expansion of $\exp(u\De)$
corresponds to an edge labeled by $(i,j)$ joining the two
vertices on which the derivatives act.
This gives the weight $u^{|E(\Ga)|}w(\Ga)$.
The factorial denominators in the exponential expansions
account for permutations of vertices and edges, yielding
the factor $1/|\Aut\Ga|$ by the orbit-stabilizer formula.
This proves the first identity.

The second identity follows from the exponential formula,
since every graph decomposes uniquely into connected components
and the weights are multiplicative with respect to disjoint unions.
\end{proof}

\begin{lemma}\label{h-c}
Assume that $h_{\la\mu\nu}\in\bQ_{\ge0}[b,e]$
for all partitions $\la,\mu,\nu\prt n$, $n\ge1$.
Then \cref{pos-conj2} holds.
\end{lemma}

\begin{proof}
We have
$Z_3=\exp\rbr{\frac1e\sum_{n\ge1}\frac1n
\sum_{\la,\mu,\nu\prt n}h_{\la\mu\nu}p_\la q_\mu r_\nu}$.
Since every monomial in $\log Z_3$ contains at least one $r$-variable,
a term contributing to $[r_\nu]Z_3$ involves at most $\ell(\nu)$ factors of $\log Z_3$.
Consequently,
\[
c_{\la\mu}^\nu
=z_\nu e^{\ell(\nu)} [p_\la q_\mu r_\nu]Z_3 \in\bQ_{\ge0}[b,e].
\]
By \cref{c:Z}, these coefficients belong to $\bZ[b,e]$, hence to $\bN[b,e]$.
By applying \cref{c3-k}, we conclude that \cref{pos-conj2} holds.
\end{proof}

\section{Hurwitz theory}
\label{hurw:sec}

The connection between the intersection theory of
Hilbert schemes and Hurwitz theory can be expressed
in terms of operators on Fock spaces.
We recall the classical Jucys--Murphy description
of weighted Hurwitz numbers and extend its geometric
realization to weighted $b$-Hurwitz numbers
using tautological cup-product operators.

\subsection{Jucys--Murphy action}

We begin with the classical Jucys--Murphy action on
the centers of symmetric-group algebras.
Its Fock-space realization provides the operator
framework for weighted Hurwitz numbers.

Let $\La=\bop_{n\ge0}\La^n$ be the graded algebra  of symmetric functions, and let $\La_\bC=\La\ts\bC$.
Let $Z_n=Z(\bC S_n)$ be the center of the group algebra $\bC S_n$,
and let $Z=\bop_{n\ge0}Z_n$.
Consider the Jucys--Murphy (JM) elements (with $X_1=0$)
\[X_j=\sum_{i=1}^{j-1}(ij)\in\bC S_n,\qquad
1\le j\le n.\]
These elements commute and,
for every $f\in\La_\bC$, we have $f(X_1,\dots,X_n)\in Z_n$
\cite{jucys_symmetric}.
We define the JM representation $\rho_Z:\La_\bC\to\End(Z)$ by
\[
\rho_Z(f)(u)=f^\circ(u):=f(X_1,\dots,X_n)\cdot u,\qquad u\in Z_n.
\]

On the other hand, consider the Frobenius characteristic map
\mac[\S I.7]
\[\ch:\bop_{n\ge0}C(S_n)\isoto \La_\bC,\qquad
f\mto \sum_{\la\prt n}z_\la\i f(C_\la)p_\la,
\]
where $C(S_n)$ is the space of class functions,
$C_\la\sbs S_n$ is the conjugacy class of cycle type $\la=(1^{m_1}2^{m_2}\dots)$ and
$z_\la=n!/\n{C_\la}=\prod_{i\ge1}i^{m_i}m_i!$.
Using the isomorphism
\[C(S_n)\isoto Z_n,\qquad f\mto\sum_{\si\in S_n}f(\si)\si,\]
we may view the Frobenius characteristic map as an isomorphism
\[\ch:Z=\bop_{n\ge0}Z_n\isoto\La_\bC,\qquad \Da_\la:=\sum_{\si\in C_\la}\si\mto z_\la\i p_\la.\]
Under this isomorphism, the Hall inner product on $\La$,
given by $\ang{p_\la,p_\mu}=\de_{\la\mu}z_\la$ \mac,
corresponds to the pairing on $Z$ given by
\[\ang{\Da_\la,\Da_\mu}=\de_{\la\mu}/z_\la.\]
Identifying $Z$ and $\La_\bC$,
the JM action on $\La_\bC$ satisfies \cite{jucys_symmetric}
\eq{\label{JM on schur}
f^\circ(s_\la)=f(c(s)\col s\in \la)\cdot s_\la,\qquad f\in\La_\bC,
}
where $s_\la$ is the Schur function
and $c(s)=j-i$ is the content of a box $s=(i,j)\in\la$.
In particular, every operator $f^\circ$ is self-adjoint
with respect to the Hall pairing, since the Schur
functions form an orthonormal basis.

%\begin{remark}
%For a finite group $G$, we may identify $Z(\bC G)$
%with the Hecke algebra $\bC[G\ms\bar G/G]$
%for the Gelfand pair $(\bar G,G)$, where $\bar G=G\xx G$ and $G\sbs\bar G$ is embedded diagonally.
%\end{remark}

\subsection{Weighted Hurwitz numbers}
\label{weighted Hurw:sec}
For a function $G(z)\in1+z\bC\pser z$,
the (disconnected) weighted Hurwitz numbers are defined by \cite{guaypaquet_generating}
\[
\ta^G(\h;p,q)
=\sum_{\la}s_\la(p)s_\la(q)
\prod_{s\in\la}G(\h c(s))
=\sum_{\n\mu=\n\nu}\sum_{k\ge0}
\h^k H^{G}_{k}(\mu,\nu)p_\mu q_\nu.
\]
We consider the series \cref{cG}
\eq{\label{cG1}
\cG(\h)=\sum_{k\ge0}\cG_k\h^k=\prod_{i\ge1}G(\h x_i)\in\La_\bC\pser\h
}
and the corresponding operators $\cG^\circ_k\in\End(Z)$.

\begin{lemma}\label{hurw=matr coeff}
The weighted Hurwitz numbers $H^{G}_{k}(\mu,\nu)$ are given by the matrix coefficients
\[H^{G}_{k}(\mu,\nu)=\ang{\Da_\mu,\cG^\circ_k \Da_\nu}.\]
\end{lemma}
\begin{proof}
The operator $\cG^\circ(\h):Z\to Z\pser\h$,
under the isomorphism $Z\iso\La_\bC$, satisfies
\cref{JM on schur}
\[\cG^\circ(\h)s_\la
=\prod_{s\in\la}G(\h c(s))\cdot s_\la.
\]
Therefore
\[\ta^G(\h;p,q)
=\cG^\circ(\h)\sum_\la s_\la(p)s_\la(q)
=\cG^\circ(\h)\sum_\la z_\la\i p_\la q_\la,
\]
where the operator acts on the $p$-variables
and $\sum_\la s_\la(p)s_\la(q)=\sum_\la z_\la\i p_\la q_\la$ is the Cauchy kernel of the Hall inner product on $\La$
\cite[I.4]{macdonald_symmetric}.
We conclude that
\[\sum_{k\ge0}H^{G}_{k}(\mu,\nu)\h^k
=[p_\mu q_\nu]\sum_\la
z_\la\i \cG^\circ(\h)(p_\la)q_\la
=[p_\mu]z_\nu\inv \cG^\circ(\h)(p_\nu)
=\frac1{z_\mu z_\nu}\ang{p_\mu,\cG^\circ(\h)(p_\nu)}.
\]
This is equal to $\ang{\Da_\mu,\cG^\circ(\h)\Da_\nu}$ in terms of the operators on $Z$.
\end{proof}

\subsection{Operator description of
weighted \tpdf{$b$}{b}-Hurwitz numbers}
\label{b-Hurw and oper}

We now extend the operator description
of weighted Hurwitz numbers to the Jack-deformed setting.
We follow conventions from \cref{hilb:A2},
with $A=H^*_T(\pt,\bC)\iso\bC[t_1,t_2]$, $\K=\bC(t_1,t_2)$
and
\[\bH=\bop_{n\ge0}\bH_n\iso \bop_{n\ge0}H^*_T(\hb Xn,\bC)\ts_A\K\iso\La_\K.
\]
For the specialization $t_2=-1$, we obtain $e=\al=t_1=b+1$.
Let $G(z)$ and $\cG(\h)=\sum_{k\ge0}\cG_k\h^k$
be defined as in \cref{weighted Hurw:sec}.
Symmetric functions $\cG_k\in\La_\bC$
induce tautological cup-product operators $\cG_k^\bul$
on $\bH\iso\La_\K$ \cref{taut action2}.

Define the (disconnected) weighted $b$-Hurwitz numbers $H^{G,b}_k(\mu,\nu)$ by
(\cf \cite{chapuy_non})
\eqs{
\ta^{G,b}(\h;p,q)
=\sum_\la\frac{J^{(\al)}_\la(p) J^{(\al)}_\la(q)}{j^{(\al)}_\la}
\prod_{s\in\la}G(\h c_\al(s))
=\sum_{\n\mu=\n\nu}\sum_{k\ge0}\h^k H^{G,b}_{k}(\mu,\nu)
p_\mu q_\nu,
}
where $c_\al(s)=\al(j-1)-(i-1)$
is the \al-content of $s=(i,j)$ \cref{al-cont}.

\begin{theorem}\label{thm:b-hurwitz-cup}
Let $t_2=-1$ and let $\D_\mu=z_\mu\i p_\mu\in\La_\K\iso\bH$ for $\mu,\nu\prt n$.
Then
\[
H^{G,b}_{k}(\mu,\nu)
=(-1)^k\ang{\D_\mu,\cG_k^\bul \D_\nu}_\bH
=(-1)^{k+n}\int_{\hb Xn}\cG_k(\hb\cO n)\cup\D_\mu\cup \D_\nu.
\]
\end{theorem}

\begin{proof}
Let $\ang{-,-}_\bH$ denote the pairing on $\La_\K$
transported from $\bH$.
Let $\la,\mu,\nu\prt n$ and let $\sJ_\la=t_2^{n}\Ja_\la(t_1p)$
\cref{J-hilb}.
By \cref{JJ}, we have
\[
\ang{\sJ_\la,\sJ_\mu}_\bH=t_2^{2n}
\angb{\Ja_\la,\Ja_\mu}_\al
=t_2^{2n}\de_{\la\mu}\ja_\la.
\]
Since $\ang{p_\la,p_\mu}_\bH=\frac{\de_{\la\mu}z_\la}{e^{\ell(\la)}}$,
we have
\[\ang{\D_\mu,\sJ_\la}_\bH
=e^{-\ell(\mu)}[p_\mu]\sJ_\la
=t_2^n(t_1/e)^{\ell(\mu)}[p_\mu]\Ja_\la
=(-1)^n(-t_2)^{n-\ell(\mu)}[p_\mu]\Ja_\la.
\]

Now we substitute $t_2=-1$.
By \cref{fJ}, we have
\[
\cG^\bul(-\h)\sJ_\la
=g_\la\cdot \sJ_\la,\qquad g_\la=\prod_{s\in\la}G(\h c_\al(s)).
\]
Using the formula
$f=\sum_{\la\prt n}\frac{\ang{f,\sJ_\la}_\bH}
{\ang{\sJ_\la,\sJ_\la}_\bH}\sJ_\la$ for $f\in\La_\K^n$, we obtain
\begin{multline*}
\sum_{\mu,\nu\prt n}
\ang{\D_\mu,\cG^\bul(-\h)\D_\nu}_{\bH}\, p_\mu q_\nu
=\sum_{\mu,\nu\prt n}p_\mu q_\nu\sum_{\la\prt n}
\frac{\ang{\D_\mu,\sJ_\la}_\bH\ang{\D_\nu,\sJ_\la}_\bH
\ang{\sJ_\la,\cG^\bul(-\h)\sJ_\la}_\bH}
{\ang{\sJ_\la,\sJ_\la}_\bH^2}\\
=\sum_{\mu,\nu\prt n}p_\mu q_\nu\sum_{\la\prt n}
\frac{g_\la}{\ja_\la}\ang{\D_\mu,\sJ_\la}_\bH\ang{\D_\nu,\sJ_\la}_\bH
=\sum_{\la\prt n}\frac{g_\la}{\ja_\la}\Ja_\la(p)\Ja_\la(q).
\end{multline*}
Therefore, for $\mu,\nu\prt n$,
\[(-1)^k\ang{\D_\mu,\cG^\bul_k \D_\nu}
=[\h^k p_\mu q_\nu]
\sum_{\la\prt n}\frac{g_\la}{\ja_\la}\Ja_\la(p)\Ja_\la(q)
=H^{G,b}_k(\mu,\nu).
\qedhere
\]
\end{proof}

\begin{remark}
Generally, for arbitrary $t_1,t_2$ and $\al=-t_1/t_2$, we have
\[\ang{\D_\mu,\cG^\bul_k \D_\nu}_\bH
=t_2^k (-t_2)^{-\ell(\mu)-\ell(\nu)}H^{G,\al-1}_k(\mu,\nu).
\]
For example, for $t_1=-t_2=t$, we have $\al=1$, $e=t^2$, $b=0$,
and
\[\ang{\D_\mu,\cG^\bul_k \D_\nu}_\bH
=(-1)^k t^{k-\ell(\mu)-\ell(\nu)}H^{G}_k(\mu,\nu).
\]
This is an analogue of \cref{hurw=matr coeff}
under the isomorphism
\[Z_\K\isoto\La_\K\isoto\bH,\qquad
\Da_\mu\mto t^{\ell(\mu)}\D_\mu.\]
This isomorphism preserves the pairings, since
$\ang{\Da_\mu,\Da_\nu}=\de_{\mu\nu}/z_\mu$
and $\ang{\D_\mu,\D_\nu}_\bH=\de_{\mu\nu}/\ze\mu$.
Under this identification, the tautological operator
$\cG_k^\bul$ corresponds to the JM operator $(-t)^k\cG_k^\circ$
\cite{li_hilberta}.
%where $\cG_k^\circ$ is the JM operator from \cref{hurw=matr coeff}.
Indeed, the weights of $\hb\cO n_X$ at $I_\la$
are $-t c(s)$, whereas the JM operator $\cG_k^\circ$ has
eigenvalues $\cG_k(c(s)\col s\in\la)$ for $\la\prt n$.
\end{remark}

\bibliographystyle{halpha}
\bibliography{hurwitz}
%\bibliography{papers}
\end{document}